\documentclass[11pt]{article}
\usepackage{amsmath,amssymb,amsthm,booktabs,array}
\usepackage[margin=1in]{geometry}
\usepackage[hidelinks]{hyperref}
\usepackage{url}
\newtheorem{theorem}{Theorem}
\newtheorem{proposition}[theorem]{Proposition}
\newtheorem{lemma}[theorem]{Lemma}

\theoremstyle{remark}

\newcommand{\Z}{\mathbb Z}

\newcommand{\file}[1]{\path{#1}}
\title{Standardness of the Dunfield--Gong sphere via square-knot surgery}
\author{Hyun Tark}
\date{}
\begin{document}
\maketitle
\begin{abstract}
We give an alternative proof that the homotopy four-sphere arising
from the specified Dunfield--Gong RBG construction for the census
knot $K_G=18\mathrm{nh}\_00000601$ is diffeomorphic to $S^4$.
Our method preserves the original marked surgery identification:
we place its dual two-component $R$-link in a three-component
$R$-link, pass to a second two-component sublink, and perform an
explicit zero-framed handleslide introducing the square knot.
Meier--Zupan's standardness theorem for generalized square knots
then applies. Consequently, the original marked disk for $K_G$
lies in the standard four-ball and is handle-ribbon. Its exterior
is a genus-five handlebody bundle over the circle. The marked
surgeries, the slide, and the diagram simplifications are supported
by executable computational certificates. Ordinary ribbonness of
$K_G$ remains open.
\end{abstract}

\begingroup
\small
\setcounter{tocdepth}{1}
\tableofcontents
\endgroup

\section{Introduction}
The relation between zero surgeries on distinct knots and smooth
four-dimensional topology gives a concrete approach to potential
exotic four-manifolds \cite{MP}. In their census study of knots through
nineteen crossings, Dunfield and Gong \cite[Theorem 5.14, Figure 19
and Table 11]{DG} constructed an RBG surgery pair with one member a
ribbon knot $K_B$ and the other
\[
 K_G=18\mathrm{nh}\_00000601.
\]
Here an RBG (red--blue--green) presentation specifies the common zero surgery, not merely
the knot types of its two members. Gluing the corresponding trace to the
exterior of the indicated ribbon disk gives a smooth homotopy
four-ball $W_{\mathrm{DG}}$ with boundary $S^3$ and a marked disk for
$K_G$. Let $X_{\mathrm{DG}}$ denote its capped sphere. The question of
whether this particular sphere is standard is stronger than the
existence of some smooth slice disk for $K_G$.

Oliveira--Smith \cite[Theorems 1.1 and 1.2]{OSmith} proposed a
Kirby-calculus proof of standardness for this sphere and described a
fibered handle-ribbon disk construction. Yaromych
\cite[Theorem 1 and Question 9]{Yar} subsequently identified an
obstruction to the first handle cancellation in that argument,
leaving standardness open. Yaromych also identified the dual
two-component $R$-link and related the original presentation to
$\mathrm{AK}(3)$ \cite[Theorem 4 and Corollary 6]{Yar}. These
results motivate the use of a different handle-theoretic route to
standardness.

Here we use a different standardization mechanism. Recall that
an $n$-component $R$-link is a zero-framed link whose surgery gives
$\#^n(S^1\times S^2)$. Keeping the original surgery marking, we turn
the handle presentation over and construct a three-component
$R$-link containing the resulting two-component $R$-link. Another
two-component sublink of that augmentation admits an explicit framed
handleslide introducing the square knot, so that Meier--Zupan's
standardness theorem \cite[Theorem 1.1]{MZ} applies.
This construction bypasses the first cancellation in
\cite[Section 2.3, Figure 6]{OSmith}. It uses the stable-equivalence
principle for $R$-links and their $R$-sublinks
\cite[Proposition 3.1]{DPY}; the new contribution is the specific
marked augmentation and square-knot slide. In terms of capped
handlebodies, the route is
\[
 X_{\mathrm{DG}}\cong X_{L_0}\cong X_V\cong X_{L_1}
 \cong X_{L_2}\cong S^4,
\]
where $V$ is a common $3R$-augmentation of $L_0,L_1$ and $L_2$
is the framed slide of $L_1$ containing the square knot.

\begin{theorem}\label{prop:kg-standard-square-link}
Fix the RBG surgery identification of \cite[Figure 19 and Table
11]{DG} and the ribbon disk for $K_B$ indicated in
\cite[Figures 2 and 5]{OSmith}. The resulting capped smooth homotopy
four-ball $X_{\mathrm{DG}}$ is diffeomorphic to $S^4$.
The original marked disk for $K_G$ lies in a standard smooth
$B^4$ and is handle-ribbon. In particular its smooth four-ball genus
is zero, and it is homotopy-ribbon and Alexander-homology-ribbon.
\end{theorem}

\begin{theorem}\label{thm:fibered}
The exterior of the particular disk in Theorem~\ref{prop:kg-standard-square-link}
is a bundle over $S^1$ with fiber a genus-five handlebody. The
boundary knot is fibered and has Seifert genus five.
\end{theorem}

To fix terminology, the handle-ribbon condition means that the
disk exterior has a smooth handle decomposition with no handles
of index greater than two. The homotopy-ribbon condition is
surjectivity on fundamental groups from the knot exterior to the
disk exterior. Alexander-homology-ribbonness is the corresponding
surjectivity on first homology of the infinite cyclic covers with
integral coefficients. The argument does not produce a ribbon
movie in the standard radial structure on $B^4$, and so does not
settle the ordinary ribbonness of $K_G$ or the Andrews--Curtis
question for the original presentation.

The paper is organized as follows. Section~\ref{sec:rlinks} recalls
the handle-theoretic reduction. Section~\ref{sec:original} proves
that the starting two-component link describes the \emph{specified}
Dunfield--Gong sphere, rather than a sphere constructed from
unmarked knot identifications. Sections~\ref{sec:marked} and
\ref{sec:slide} give the exact augmentation and slide. Section
\ref{sec:fibered} identifies the fibered exterior of the retained
disk, and Section~\ref{sec:replay} describes the computational
certificates and their scope.

\subsection*{Acknowledgments and AI use}
The author thanks his advisor, Jacob Rasmussen, for helpful
discussions throughout the development of this research, and Nathan
Dunfield for a helpful discussion of the Dunfield--Gong knots and
the status of the related standardness argument.
The original RBG construction and census data of Dunfield and
Gong, and the Kirby diagrams of Oliveira--Smith, are essential
inputs and are credited where used. Generative AI (OpenAI
ChatGPT, including separate reasoning and coding sessions) was
used substantially in developing the argument, writing the
manuscript, implementing the computational certificates, and
carrying out adversarial checks. The author directed the research
questions and the verification workflow. The replay uses distinct
implementations for several checks, including actual marked
peripheral maps and literal presentation moves; these AI-assisted
checks do not constitute independent human refereeing. The
accompanying computational materials are provided to facilitate
independent examination of the claims.

\section{R-links and capped handlebodies}\label{sec:rlinks}
A zero-framed $n$-component link $L$ in $S^3$ is an $nR$-link if
its zero surgery is $\#^n(S^1\times S^2)$. Its zero-framed
two-handle trace, capped by $n$ three-handles and a four-handle,
is a closed homotopy sphere, denoted by $X_L$. Indeed it is
simply connected with Euler characteristic two, and therefore
a homotopy four-sphere. The cap is determined up to
diffeomorphism by the extension theorem of
Laudenbach--Po\'enaru \cite{LP}.

The following elementary stable-equivalence principle also appears in
Diao--Pan--Yan \cite[Proposition 3.1]{DPY}. We give the capped-manifold
argument, since this is the precise conclusion used here.

\begin{lemma}\label{lem:subpair-cancel}
Suppose that $V$ is a three-component $R$-link and that $P$ is
a two-component sublink which is a two-component $R$-link.
Then the closed homotopy four-spheres $X_V$ and $X_P$ determined
by these links are diffeomorphic.
\end{lemma}
\begin{proof}
The construction of $X_V$ consists of a zero-handle, the three
zero-framed two-handles, three three-handles and a four-handle.
Attach the two-handles of $P$ first. Their outgoing boundary is
$\#^2(S^1\times S^2)$, and the remaining component is a framed
knot in this manifold whose surgery produces
$\#^3(S^1\times S^2)$.
By Meier--Schirmer--Zupan \cite[Theorem 5.1]{MSZ}, this knot
is an unknot in a ball and the surgery framing there is zero.

Consequently the remaining two-handle creates a split
$S^1\times S^2$ summand in the boundary. The meridional sphere of this
new summand intersects the belt circle of the two-handle in one
point. Choose a three-handle attached along this sphere and cap the
other two summands with the remaining three-handles, followed by the
four-handle. The choice of capping handlebody is allowed by the
extension theorem of Laudenbach--Po\'enaru \cite{LP}.
The new two-handle and the corresponding three-handle cancel.
The remaining handle decomposition is that of $X_P$.
\end{proof}

\begin{lemma}\label{lem:disk}
Let $L$ be an $nR$-link such that $X_L$ is diffeomorphic to $S^4$.
Each original component of $L$ bounds a handle-ribbon disk in the standard
four-ball, using its original core disk.
\end{lemma}
\begin{proof}
Let $B_L$ be the complement of the interior of the original
zero-handle in $X_L$. It is obtained from $S^3\times I$ by the
two-, three- and four-handles above. For a component $K$ of $L$,
the annulus $K\times I$ together with the core of its attached
two-handle is a smoothly and properly embedded disk $D_K$ with
boundary $K$ on the original $S^3$.

Turning this relative handle decomposition upside down describes
$B_L$ using one zero-handle, $n$ one-handles and $n$ two-handles.
The disk $D_K$ is the co-core of the corresponding reversed
two-handle, extended through the boundary collar. Drilling its
regular neighborhood removes that two-handle: the complement of
a small neighborhood of $\{0\}\times D^2$ in
$D^2\times D^2$ is a collar of the two-handle attaching region
$S^1\times D^2$. All other handles remain of index zero, one or
two. This proves the handle-ribbon property in $B_L$.

It remains to establish that $B_L$ is the standard four-ball. A
diffeomorphism $X_L\to S^4$ sends the original zero-handle to a
smoothly embedded standard $B^4$ in $S^4$. Any such embedded ball
can be isotoped to a sufficiently small ball by contracting its
domain inside itself. The resulting small smooth ball is isotopic
in a coordinate chart to a round ball (shrink further and use the
derivative at its center). The isotopies of embeddings extend to
ambient isotopies by isotopy extension. The complement of the
round ball in $S^4$ is standard, so $B_L\cong B^4$. This does
not assume the smooth Schoenflies conjecture for an arbitrary
embedded three-sphere: one side is already an identified standard
ball. The disk $D_K$ therefore lies in a standard four-ball.

The handle-ribbon condition implies the homotopy-ribbon condition
by reversing the exterior handle decomposition relative to its
boundary: all relative handles have index at least two, so the
boundary fundamental group surjects onto the exterior group.
The boundary of the disk exterior is the zero surgery on $K$;
the inclusion of the original knot exterior onto this surgery
is surjective on fundamental groups by van Kampen. The required
surjection from the knot exterior follows.
The corresponding infinite cyclic cover homology map is also
surjective, giving Alexander-homology-ribbonness.
\end{proof}

\section{Identifying the original marked sphere}\label{sec:original}
We now identify the precise dual $2R$-link for the sphere in
Theorem~\ref{prop:kg-standard-square-link}. This step is important:
identifying the individual knot types of two components would not
identify their joint surgery trace.

\begin{proposition}\label{prop:original-bridge}
The actual zero-framed 71-crossing two-component diagram $L_0$
used below has capped sphere $X_{L_0}\cong X_{\mathrm{DG}}$, up
to orientation. Its component numbered zero is the marked
$K_G$; the other component is $13n469$ up to mirror and
orientation. The original $K_G$ disk for $W_{\mathrm{DG}}$
corresponds to the original core of component zero when the
handle presentation is turned over.
\end{proposition}

\begin{proof}
Use meridian--preferred-longitude columns $(\mu,\lambda)$
in the recorded three-dimensional peripheral systems; slopes
are unoriented. Let $D$ be the two-cusped exterior obtained by
$+1$ filling the red component of the RBG link in
\cite[Figure 19 and Table 11]{DG}, with remaining cusps $B,G$.
Let $O$ be the blue--red two-component exterior in
\cite[Figure 5, left]{OSmith}, before the band surgery.
The archived marked transport reconstructs the actual
RBG diagram from the recorded vector input. The oriented linking numbers
in order $RB,RG,BG$ are $-1,-1,2$ and the offsets $(18,0,7)$
give its Table~11 link code
\begin{center}\small\texttt{ycjkdnhQyUtMsaVweFIRCXOBgLJDkP}.\end{center}
The pinned transport replay gives the following exact comparisons
after canonical retriangulation.
Here a dash leaves a cusp open.
\[
\begin{array}{c|c|c}
\text{map}&\text{tetrahedra}&\text{peripheral matrices}\\ \hline
D(\lambda_B,-)\longrightarrow X_{K_G}^{\mathrm{ext}}&14&I\\
D(-,\lambda_G)\longrightarrow X_{K_B}^{\mathrm{ext}}&13&I\\
D\longrightarrow O&24&-I,\quad
\begin{pmatrix}-1&1\\-1&0\end{pmatrix}
\end{array}
\]
The notation $X_K^{\mathrm{ext}}$ here means the knot exterior
in $S^3$, not the capped four-manifold. These maps preserve
the actual cusps and carry the specified slopes, not just the
unmarked homeomorphism type of the filling. On the second cusp
in the last row, writing $C$ for the red attaching curve in
$O$, we have
\[
 \lambda_G\longmapsto\mu_C,\qquad
 \mu_G\longmapsto-(\mu_C+\lambda_C)=-\beta.
\]
Thus the core of the $\lambda_G$ filling, with its specified
zero-framed parallel, becomes the attaching curve $C$ with
slope $\beta=\mu_C+\lambda_C$. This identifies the framed
surgery dual, rather than an arbitrary knot in the common
zero surgery.

Let $P$ denote the four-component exterior obtained from the
recorded dotted-handle presentation in Figure 5, right,
of \cite{OSmith}; its order is the two dotted minima $x,y$,
then the red attaching curve $C$ and the purple band handle
$A$. The actual local oriented saddle in the pinned diagram
smooths the blue component to two unknotted minima.
The saddle smooths blue self-crossing number 3 (visits 9 and 58
in the 114-visit list). The two new minimum lists have 48 and 64 visits. Put the longer
first and retain the red list. Reversing the second list and cyclically shifting
the three component lists by $(55,24,21)$ yields the pinned signed
70-crossing correspondence with the right-hand diagram after deletion
of the band handle. In the longer diagrams, the band handle meets the blue minimum at slots
9,10 and the black minimum at slots 24,25; the red component is
disjoint from this local move. The two
minima form an unlink: their Wirtinger group reduces freely
on the two meridians, and their primitive preferred longitudes
are trivial in this group. The longitude disks given by
Dehn's lemma, made disjoint by innermost-circle surgery, give
the unlink disks. The specified return band gives the original
ribbon disk for $K_B$. Carving the two minima gives the
one-handles $x,y$ and the band gives the zero-framed handle $A$.
The red curve misses the saddle ball. Thus this is the indicated
ribbon disk, not an appeal to uniqueness among all ribbon disks
for $K_B$.

In the dotted diagram the framed two-handle $C$ has coefficient
$+1$ and $A$ has coefficient zero. Replacing the dots by zero
surgeries gives the two-cusped exterior
\[
 V_0=P(\lambda_x,\lambda_y,-,-).
\]
It has the two exact fillings
\[
 V_0(\beta,\lambda_A)\cong S^3,
 \qquad
 V_0(\mu_C,\mu_A)\cong\#^2(S^1\times S^2).
\]
The first is the outgoing boundary of $W_{\mathrm{DG}}$, and
the second is the inverse surgery boundary from the two dotted
circles. Therefore the two solid-torus filling cores of the
first surgery are the actual two belt circles of the original
two-handles. In inverse surgery they form a $2R$-link. Their
framing matrix is zero, since it is a $2\times2$ integral
linking matrix presenting $H_1\cong\Z^2$. Turning over the handle
decomposition and capping the resulting boundary identifies
the corresponding capped sphere with $X_{\mathrm{DG}}$.
Uniqueness of the cap is \cite{LP}.

For completeness, the exact marked two-cusp triangulation of
$V_0$ is stored as \file{pairs/12a.tri} in the pinned
\file{KG_Marked_Cancellation_Replay.zip}. The archived transport
index identifies this member as the diagram with both original
handles drilled. The native 71-crossing link $L_0$ in the present
certificate has an exact combinatorial peripheral map from this
triangulation, with cusp order $(0,1)$ and matrices
\[
 P_C=\begin{pmatrix}0&-1\\1&-1\end{pmatrix},
 \qquad
 P_A=\begin{pmatrix}0&-1\\1&0\end{pmatrix}.
\]
In particular,
\[
\begin{array}{c|cc}
&\text{old attaching slope}&\text{old inverse-surgery slope}\\ \hline
C &P_C(\beta)=-\mu_0 &P_C(\mu_C)=\lambda_0\\
A &P_A(\lambda_A)=-\mu_1 &P_A(\mu_A)=\lambda_1
\end{array}
\]
in the meridian--longitude coordinates of $L_0$. Thus both
fillings, with their full peripheral systems, are preserved on
the \emph{same} actual exterior. Its component zero has
also been independently compared to the native D--G census
diagram and a second reconstruction of the RBG knot, with
diagonal meridian--longitude matrices. Component one is matched
in the same manner to the recorded $13n469$ exterior.
The original red cocore becomes the component-zero core after
turning the handle decomposition over. This proves the marked
assertions and the capped-sphere identification.
\end{proof}

\section{The marked three-component augmentation}\label{sec:marked}
The certificate begins with the native 71-crossing diagram $L_0$
of Proposition~\ref{prop:original-bridge}. It records an actual
three-cusp triangulation and two distinct choices of meridional
filling, leaving two-component sublinks $L_0,L_1$. All slope
comparisons below are exact marked combinatorial isomorphisms;
numerical volume agreement or a matching knot invariant is not
accepted as an identification.

The triangulation \file{square_route/Triple_Exterior.tri} has three torus
cusps, numbered $0,1,2$. In its native peripheral basis the marked
meridians and longitudes are
\[
 \mu_i=(0,1), \qquad \lambda_i=(1,0)
 \quad (i=0,1,2)
\]
as unoriented slopes. Filling all three meridians gives $S^3$
(the final Regina triangulation is \texttt{bkaagj}, recognized as
the three-sphere). The three solid-torus cores therefore form an
actual embedded link $V$ in $S^3$, with exterior $E$. This argument
requires no inference from a homology class to an embedded curve.

In this exterior $H_1(E)\cong\mathbb Z^3$, and the three peripheral
homology maps each have rank one and kill the indicated primitive
longitude. Since the meridians of a link exterior in $S^3$ form a
basis of its first homology, each such longitude is the preferred
longitude: a primitive slope intersecting the meridian once differs
from the preferred longitude by an integral meridional multiple,
and its own meridional coefficient vanishes. In particular the link
is algebraically split and all the stated surgery framings really
are zero.

Meridional filling of cusp 2 recovers the original pair $L_0$ by
an exact combinatorial isomorphism of the marked exteriors. In
standard meridian--longitude coordinates the cusp permutation is
$(1,0)$ and the two matrices are $-I,I$. Meridional filling of cusp
1 recovers the actual 52-crossing diagram $L_1$, with an available
marked isomorphism having permutation $(0,1)$ and both matrices
$-I$. The component identification agrees with the census marking:
cusp 1 is the component $K_G$ of the recovered pair $L_0$.

The following closed fillings have certificates from the literal
dual-spine group presentations:
\begin{center}
\begin{tabular}{lccr}
\toprule
Link & $H_1$ & $\pi_1$ & elementary moves \\
\midrule
$V$ & $\mathbb Z^3$ & $F_3$ & 18 \\
$L_0$ & $\mathbb Z^2$ & $F_2$ & 9 \\
$L_1$ & $\mathbb Z^2$ & $F_2$ & 9 \\
$L_2$ (the slide below) & $\mathbb Z^2$ & $F_2$ & 7 \\
\bottomrule
\end{tabular}
\end{center}
The fillings are closed, connected, valid and orientable.
The presentations are obtained by collapsing a spanning tree
of the dual one-skeleton of the closed triangulation and reading
the oriented dual two-cell relations. The elementary Tietze
certificates are independently replayed without a group recognizer:
trivial relators are dropped, generators occurring exactly once
in a relation are eliminated, and explicit relator multiplications
are checked in the free group.

A closed orientable three-manifold with free fundamental group
$F_n$ is $\#^n(S^1\times S^2)$. Indeed, prime decomposition
splits its group as a free product. An irreducible prime with
infinite fundamental group is aspherical, and has nonzero third
integral group homology, impossible for a subgroup of a free
group. A nontrivial finite prime group is impossible because free
groups are torsion-free. The simply connected primes are
three-spheres by the three-dimensional Poincar\'e theorem.
Thus the nontrivial summands are exactly the indicated
$S^1\times S^2$ summands.
We conclude, using exact marked surgeries rather than a
homological substitute, that $V$ is a $3R$-link and both $L_0,L_1$
are $2R$-links. Lemma~\ref{lem:subpair-cancel} gives
\[
 X_{L_0}\cong X_V\cong X_{L_1}.
\]

\section{An actual square-knot handleslide}\label{sec:slide}

Starting with the pinned 52-crossing diagram of $L_1$, take the
zero-framed parallel of component zero. The component writhes of
the diagram are $(-3,3)$, so the cabling construction adds three
positive Reidemeister-I curls to the parallelized component before
forming its blackboard parallel. Both parallel copies have
preferred zero linking. The resulting cabled diagram has 129
crossings and material component indices $(1,0,2)$, in the
order of the original component zero, its parallel, and the
other component.

The band lies within face 37 of the cabled planar diagram, with
head ports $(18,1)$ and $(29,1)$ in the recorded crossing-port
labelling. These belong to the other component and the parallel
copy respectively. Swapping the two endpoint connections gives
the actual framed handleslide diagram $L_2$ with 129 crossings.
Its linking matrix remains zero, and the raw-to-simplified
79-crossing diagram has an exact marked exterior isomorphism
with identity cusp permutation and both peripheral matrices $I$.
The replay includes the original, cabled, raw and simplified PD
codes and the explicit face-band check. An independent orthogonal grid realization of the band is the
rectangle $[9,12]\times[171/10,179/10]$, joining edges 194 and 26;
its interior avoids the projection. The zero-surgery certificate
above independently identifies $L_2$ as a $2R$-link.

The changed component can be isolated directly from the raw
129-crossing slide diagram. Its induced knot diagram has 55 crossings.
In the 79-crossing marked simplification of the link, the same component
has 22 crossings. Both diagrams reduce to the six-crossing diagram
\[
 \begin{split}
 &(6,9,7,10),\ (4,2,5,1),\ (10,7,11,8),\\
 &(2,6,3,5),\ (0,4,1,3),\ (8,11,9,0).
 \end{split}
\]
The local Reidemeister certificates are summarized in
Table~\ref{tab:square-moves}. In particular, the direct 55-crossing
route does not depend on the intermediate 79-crossing exterior
simplification for recognition of the changed component.

\begin{table}[htbp]
\centering
\begin{tabular}{@{}lrrrr@{}}
\toprule
Knot diagram path & Type I & Type II & Type III & Total \\
\midrule
$55\to6$ (direct) & 7 & 21 & 52 & 80 \\
$22\to6$ (shorter) & 2 & 7 & 25 & 34 \\
$22\to6$ (original) & 2 & 7 & 159 & 168 \\
\bottomrule
\end{tabular}
\caption{Local moves on the isolated changed component, not on the
entire two-component link. No minimality is asserted.}
\label{tab:square-moves}
\end{table}

Each recorded move is checked on the oriented plane rotation system,
including the local face and over/under data. The final rotation system
is identified with the displayed planar diagram by an explicit
crossing-port isomorphism. Its crossings split as
$\{0,2,5\}$ and $\{1,3,4\}$ with exactly two shared connecting
edges, labelled $0$ and $6$. The two closures give three-crossing
trefoils of opposite signs. Hence the changed component is the square
knot $Q_{3,2}=T_{3,2}\#T_{-3,2}$.
All three paths and their verifiers are supplied; the original
168-move witness is retained as an independent comparison.
No conclusion here rests on the Alexander polynomial or Floer
homology alone.

Since $L_2$ contains $Q_{3,2}$, the associated homotopy four-sphere
$X_{L_2}$ satisfies the hypotheses of Meier--Zupan
\cite[Theorem 1.1]{MZ} and is diffeomorphic to $S^4$.
A two-handle slide preserves the associated closed four-manifold,
and therefore
\[
 X_{L_0}\cong X_V\cong X_{L_1}
 \cong X_{L_2}\cong S^4.
\]
Apply Lemma~\ref{lem:disk} to the original component $K_G$ of
$L_0$. The original disk, rather than a disk transported as a
component through band changes, now lies in the standard $B^4$
and has a handle-ribbon exterior. Together with Proposition~\ref{prop:original-bridge}, this proves
Theorem~\ref{prop:kg-standard-square-link}.

\section{The fibered exterior of the retained disk}\label{sec:fibered}
We show that the conclusion concerns the original disk, not just
the existence of an alternative Casson--Gordon disk. The two pinned
native diagrams of $K_G$ give identical knot Floer homology over
$\mathbb F_2$. The nonzero bidegrees have $M=A$, and the ranks are
\[
\begin{array}{c|rrrrrrrrrrr}
 A&-5&-4&-3&-2&-1&0&1&2&3&4&5\\ \hline
\dim \widehat{HFK}_{A}&1&2&1&1&4&7&4&1&1&2&1 .
\end{array}
\]
The script and both actual marked PDs are included in the fibered
disk replay. Thus the knot has Seifert genus five by genus detection
\cite{OzSz} and is fibered by the knot Floer fibering theorem
\cite{Ni}. This computation uses the standard implementation
of knot Floer homology, rather than a hand computation of its
differentials.

\begin{proof}[Proof of Theorem~\ref{thm:fibered}]
Write $Q=K_G$ and let $J$ be the other component of the original
marked $2R$-link $L_0$. By Theorem~\ref{prop:kg-standard-square-link},
the original core disk $D_Q$ lies in a standard four-ball.
Attaching the $Q$ handle first and drilling its extended core
replaces that first trace by a collar of
$Y_Q=S^3_0(Q)$. In local handle coordinates, the remainder of the
handle is the product of a disk with an annulus, giving the collar
of the attached surgery solid torus with the specified zero
framing. Thus the exterior of \emph{this} disk is the relative
trace obtained by attaching the other handle $J$ to $Y_Q\times I$
and capping by the prescribed three- and four-handles.

Apply Meier--Zupan \cite[Lemma 3.9 and Theorem 1.5]{MZ} to the
marked original pair. In the proof of their Theorem 1.5, Claim 1
constructs a Casson--Gordon derivative in a closed fiber of
$Y_Q$ and Claim 2 gives the relative slide statement: after
adding $g-1$ split zero-framed unknots, the link consisting of
$J$ and these unknots slides in $Y_Q$ to that derivative.
Here $g=5$. These are four canceling two-/three-handle
stabilizations of the relative exterior trace, supported away
from the removed core. The slides are performed in $Y_Q$,
and hence fix the marked incoming boundary, without sliding
the $Q$ handle. This point, rather than a statement of stable
equivalence only in $S^3$, is what retains the original disk.

The outgoing surgery boundary is now
$\#^{g+1}(S^1\times S^2)$. Laudenbach--Po\'enaru \cite{LP}
allows the relative diffeomorphism to extend over the cap.
Meier--Zupan \cite[Lemma 2.5 and Proposition 2.6]{MZ}
identify this derivative trace and cap with the handlebody
mapping torus $H\times_{\Phi}S^1$, where $H$ has genus five
and the monodromy extends the closed fiber monodromy of $Q$.
Thus the marked original disk exterior is this bundle. Its
boundary fibration is the one on the actual zero surgery,
with the meridional product structure on the normal boundary
of the disk. In particular the original $D_Q$ is a fibered
handle-ribbon disk in the standard four-ball.
\end{proof}

As a separate check of the marking, the replay derives an explicit
free-by-cyclic presentation of the original disk exterior group.
In the actual closed-surgery spine, with free generators $a,b$,
the retained companion core word is
\[
 a^{-1}b^{-1}a^{-1}bab^{-1}ab^{-1}a^{-1}a^{-1}a^{-1}b.
\]
Its exponent vector is $(-3,-1)$, and the marked $Q$ meridian
has vector $(2,1)$. Killing the companion word and putting
$t=a$, $x=ba^3$, the Reidemeister--Schreier rewriting with
$x_i=t^ixt^{-i}$ gives, after shifting indices,
\[
 x_1^{-1}x_0x_1^{-1}x_5^{-1}x_2=1 .
\]
The last and first indices occur once, so their translates
give recursive elimination in both directions. The kernel of
the abelianization is free on $x_0,\ldots,x_4$, and the deck
automorphism has the form
\[
 \alpha(x_i)=x_{i+1}\quad(0\leq i<4),\qquad
 \alpha(x_4)=x_2x_1^{-1}x_0x_1^{-1}.
\]
Its inverse sends $x_i$ to $x_{i-1}$ for $i>0$ and
$x_0$ to $x_0x_1^{-1}x_4x_0$. This group calculation checks
compatibility with the geometric fiber identification but is
not, by itself, a proof that the exterior is a bundle or an
identification of the full handlebody mapping class. In
particular the genus five of the handlebody fiber is not the
smooth four-ball genus; the latter is zero.

\section{Scope and reproducibility}\label{sec:replay}
Meier--Zupan also prove Weak Property $2R$ for generalized
square knots. That result permits canceling one-/two-handle
(Hopf) pairs, and is not the assertion of Stable Property $R$
using only canceling two-/three-handle pairs. Our use of their
theorem establishes standardness of the original ball. It does
not supply a ribbon movie or establish that the original disk
is ribbon, and it does not supply a trivialization of the
original Andrews--Curtis presentation. We make no claim of a
counterexample to the slice--ribbon conjecture.

Reproducibility materials are deposited at Zenodo,
\href{https://doi.org/10.5281/zenodo.25819760}{doi:10.5281/zenodo.25819760}.

The archive \file{KG_Standardness_Reproducibility.zip} retains
the original marked construction,
the actual square-link chain and an independent checking package
for that chain. The main inputs and checks are summarized below;
the path names are relative to the corresponding nested replay
archive.

\begin{center}\small
\begin{tabular}{@{}p{.32\linewidth}p{.63\linewidth}@{}}
\toprule
Certificate & Input and check \\
\midrule
Original RBG marking &
\file{pairs/12a.tri}, \file{pairs/index.json},
\file{transport.py}; marked two-cusp identifications and
specified fillings in \file{KG_Marked_Cancellation_Replay.zip}.\\
Native dual pair &
\file{square_route/original_link.json},
\file{DG_Census_KG_PD.json} and \file{KG_SOURCE.json};
exact meridian--longitude comparisons.\\
Three-component extension &
\file{Triple_Exterior.tri}, \file{Triple_Recorded_Fillings.json};
actual meridional fillings and marked preferred longitudes.\\
Closed surgeries &
\file{closed_group_certificates.json},
\file{verify_literal_tietze.py}; exact free-group reductions and
closed triangulation checks.\\
Framed slide &
\file{Node5_Link.json}, \file{Node5_Square_Slide.json};
actual zero-framed cable, common-face band and raw-to-simplified
marked diagram.\\
Square knot &
\file{short_square_replay/verify_short_paths.py};
\file{data/short.json}, \file{data/short22.json} and
\file{data/Square_R_Move_Trace.json} within that directory:
80-, 34- and 168-move paths and the signed trefoil decomposition.\\
Fibered exterior &
\file{KG_Fibered_Standard_Disk_Independent_Followup_PRIVATE.zip};
native HFK inputs, actual surgery-core marking and group replay.\\
\bottomrule
\end{tabular}
\end{center}

The additional local-move and orthogonal-grid checks use only the Python standard library.
The principal scripts use Python 3.12, SnapPy 3.3.2,
Regina 7.4.1, Spherogram 2.4.1 and SymPy 1.14.0.
The companion HFK computation uses the knot Floer package
specified in the replay. The closed group certificates record
literal elementary moves, and their checking does not depend
on heuristic group recognition. The marked peripheral isomorphisms
and PL triangulation validity checks use the corresponding
triangulation programs. No numerical-volume match is substituted
for a marked combinatorial identification.

The alternative independently verified three-cusp augmentation
has its own native slope convention (the third meridian there
is $(-1,1)$); Section~\ref{sec:marked} uses the primary convention
with all three meridians $(0,1)$. The proof uses neither an
unmarked triangulation simplification of the closed four-manifold
nor a conjectural handleslide reduction.

The Zenodo archive is a fixed copy for examination of this version.
It includes a manifest, the precise command sequence, and attribution
for external inputs. The computational material and the proof have
not received human peer review.

\phantomsection

\end{document}